\documentclass[11pt,reqno]{amsart}
\usepackage[T1]{fontenc}
\usepackage{lmodern}
\usepackage[expansion=false]{microtype}
\usepackage[a4paper,margin=29mm]{geometry}
\usepackage{mathtools,amssymb}
\usepackage{booktabs,tabularx}
\usepackage{xcolor}
\usepackage{hyperref}
\hypersetup{colorlinks=true,linkcolor=blue!45!black,citecolor=blue!45!black,
  urlcolor=blue!45!black,pdftitle={Ray uniqueness for the one-points of the Bessel function J0},
  pdfauthor={Yuankai Guo, Xiaozhe Hu, Jiayuan Yin}}
\newtheorem{theorem}{Theorem}[section]
\newtheorem{proposition}[theorem]{Proposition}
\newtheorem{lemma}[theorem]{Lemma}
\newtheorem{corollary}[theorem]{Corollary}
\theoremstyle{remark}
\newtheorem{remark}[theorem]{Remark}
\numberwithin{equation}{section}
\DeclareMathOperator{\Log}{Log}

\newcommand{\C}{\mathbb C}
\newcommand{\R}{\mathbb R}
\newcommand{\Z}{\mathbb Z}
\newcommand{\Q}{\mathcal Q}
\newcommand{\ii}{\mathrm i}
\newcommand{\ee}{\mathrm e}
\newcommand{\dd}{\,\mathrm d}
\newcommand{\code}[1]{\texttt{\detokenize{#1}}}
\newcommand{\half}{\tfrac12}
\title[Ray uniqueness for Bessel one-points]{Ray uniqueness for the one-points\protect\\
of the Bessel function \texorpdfstring{$J_0$}{J0}}
\author{Yuankai Guo}
\email[Yuankai Guo]{guoyk6@alumni.sysu.edu.cn}
\author{Xiaozhe Hu}
\email[Xiaozhe Hu]{1928691854@qq.com}
\author{Jiayuan Yin}
\email[Jiayuan Yin]{yinjy9@alumni.sysu.edu.cn}
\date{September 14, 2026}
\subjclass[2020]{Primary 30D35; Secondary 33C10, 68V15}
\keywords{Bessel function, one-point, ray uniqueness, two-radius theorem,
  harmonic function, Hankel function, formal verification, Lean}

\begin{document}
\begin{abstract}
We prove that the equation $J_0(z)=1$ has at most one nonzero solution on each
ray from the origin. This gives an affirmative answer to the question
attributed to L.~Zalcman in Problem~2.45 of Hayman and Lingham's
\emph{Research Problems in Function Theory}.
Together with the Delsarte--Lions two-radius theorem, this removes the
exceptional radius ratios from the circular-mean characterization of
harmonic functions on $\R^2$.
The proof combines a uniform estimate for normalized Hankel functions with
the logarithmic modulus and phase equations at a one-point. Two one-points
on the same ray must have the same phase index and lie less than $1/3$ apart;
a Cauchy estimate then excludes such a pair. The required Hankel estimate is
derived from a horizontal integral equation, whose normalization is established
directly from the Neumann integrals with explicit control of logarithmic
endpoint errors. No enumeration or numerical certification of zeros is used.
The ray-uniqueness theorem has a complete Lean~4 formalization.
\end{abstract}
\maketitle

\section{Introduction}

Let
\begin{equation}\label{eq:Jseries}
 J_0(z)=\sum_{m=0}^{\infty}\frac{(-z^2/4)^m}{(m!)^2},\qquad z\in\C,
\end{equation}
be the Bessel function of the first kind of order zero. A \emph{one-point}
is a point at which $J_0$ takes the value $1$. We consider rays with the
origin deleted:
\[
 R_\theta=\{r\ee^{\ii\theta}:r>0\},\qquad \theta\in\R.
\]
The deletion is essential since $J_0(0)=1$.

Problem~2.45 in Hayman and Lingham~\cite[p.~43]{HaymanLingham}, attributed
there to L.~Zalcman, asks whether each such ray contains at most one
one-point. The accompanying discussion notes that asymptotics give finiteness
on each ray; the 2019 update records that no progress had been reported to
the authors of the problem collection. Our main result is the following.

\begin{theorem}\label{thm:main}
For every $\theta\in\R$ and every $r_1,r_2>0$,
\[
 J_0(r_1\ee^{\ii\theta})=J_0(r_2\ee^{\ii\theta})=1
 \quad\Longrightarrow\quad r_1=r_2.
\]
\end{theorem}

\subsection{Relation to the two-radius theorem}

The significance of Problem~2.45 lies in its connection with a converse
to the mean-value property for harmonic functions, a connection already
noted in the problem collection. For a continuous function $f$ on $\R^2$,
write
\begin{equation}\label{eq:circular-mean}
 M_r f(x)=\frac1{2\pi}\int_0^{2\pi}
       f\bigl(x+r(\cos t,\sin t)\bigr)\dd t,\qquad r>0.
\end{equation}
A harmonic function satisfies $M_r f=f$ for every $r>0$. The
Delsarte--Lions two-radius theorem~\cite{DelsarteLions}, in its planar
case, provides a converse using two fixed radii, subject to a condition
on their ratio. In the formulation developed in
\cite[Part~III, pp.~138--141]{DelsarteLectures}, the possible obstruction
is a nonzero common solution of
\[
 J_0(a\zeta)=J_0(b\zeta)=1.
\]
For distinct positive radii, the corresponding exceptional set can thus
be written as
\begin{equation}\label{eq:exceptional-set}
 E_2=\{q>0:q\ne1,\ \exists z\in\C\setminus\{0\},\
                    J_0(z)=J_0(qz)=1\}.
\end{equation}
Theorem~\ref{thm:main} gives $E_2=\varnothing$ and hence the following
consequence.

\begin{corollary}[Planar two-radius characterization]\label{cor:two-radius}
Let $a,b>0$ with $a\ne b$, and let $f:\R^2\to\R$ be continuous. Then $f$
is harmonic if and only if
\[
 M_a f(x)=M_b f(x)=f(x)\qquad\text{for every }x\in\R^2.
\]
\end{corollary}

\begin{proof}
First suppose that $f$ is $C^2$. The Delsarte--Lions criterion applies
when $J_0(a\zeta)-1$ and $J_0(b\zeta)-1$ have no common zero other than
their double zero at $\zeta=0$. The order at zero follows from
\eqref{eq:Jseries}. A nonzero common zero would place the distinct
one-points $a\zeta$ and $b\zeta$ on the same ray, contradicting
Theorem~\ref{thm:main}. Thus $f$ is harmonic.

For continuous $f$, take a smooth, compactly supported approximate
identity $\rho_\varepsilon$ on $\R^2$ and put
$f_\varepsilon=f*\rho_\varepsilon$. For fixed $r$ and centers in a compact
set, the convolution and circular-mean integrals sample $f$ only on a
compact set. They are therefore absolutely convergent and may be
interchanged by Fubini's theorem, without any growth assumption on $f$.
Thus $M_r f_\varepsilon=(M_r f)*\rho_\varepsilon$, so
$f_\varepsilon\in C^\infty(\R^2)$ satisfies the same two mean-value
identities on the whole plane. By the preceding argument, each
$f_\varepsilon$ is harmonic. Since $f_\varepsilon\to f$ locally
uniformly, $f$ is harmonic as well. The reverse implication is the
classical mean-value property.
\end{proof}

Thus the contribution to the classical theorem is the removal of the
exceptional-set condition in its planar circular-mean case: any two
distinct positive radii suffice, with no further restriction on their
ratio. The averaging test for harmonicity no longer requires a choice of
radii avoiding a special-function exceptional set. This conclusion
concerns all centers in the whole plane; it makes no assertion about
local-domain variants or the exceptional sets in other dimensions.
The two-radius criterion is a classical input to
Corollary~\ref{cor:two-radius}; the result proved here makes its spectral
condition automatic.

\subsection{Outline of the proof}

The argument does not locate the one-points individually. After reduction
to the first quadrant, each one-point $z=r\ee^{\ii\theta}$ satisfies
\begin{equation}\label{eq:intro-root}
 z=2\pi n+\frac\pi4+\frac{\ii}{2}\Log(2\pi z)-\ii u(z),
 \qquad n\in\Z,\qquad |u(z)|<\frac1r.
\end{equation}
The modulus equation forces two one-points on the same ray to be close
enough that the phase equation gives equal integer indices. A local
holomorphic logarithm then has Lipschitz constant at most $9/10$, whereas
the real projection of the ray has slope greater than $15/16$. These
inequalities are incompatible with two distinct one-points.

The special-function input is proved in Section~\ref{sec:hankel} and
Appendix~\ref{app:normalization}. This avoids assuming a sectorial remainder
estimate for either Hankel function. Sections~\ref{sec:prelim}--\ref{sec:local}
give the geometric argument. Section~\ref{sec:formal} describes the precise
formal statement and the scope of the machine verification.

Throughout, $\Log$ denotes the principal logarithm, and positive square
roots of positive real numbers are denoted by $\sqrt{\cdot}$. Complex square
roots on the slit plane are defined by $\sqrt z=\exp(\Log z/2)$. We write
\[
 \Q=\{z\in\C:\Re z>0,\ \Im z>0\}.
\]
All logarithms of positive real numbers are real logarithms.

\section{A uniform normalized Hankel estimate}\label{sec:hankel}

Let $\gamma$ be Euler's constant and $H_m=\sum_{j=1}^m j^{-1}$, with $H_0=0$.
On the slit plane define the principal second-kind Bessel function by
\begin{equation}\label{eq:Yseries}
 Y_0(z)=\frac2\pi\left\{\bigl(\Log(z/2)+\gamma\bigr)J_0(z)
       -\sum_{m=0}^{\infty}H_m\frac{(-z^2/4)^m}{(m!)^2}\right\}.
\end{equation}
This is the usual principal-branch series~\cite[Eq.~10.8.2]{DLMFseries}.
Put
\begin{align}
 A(z)&=\frac{\sqrt{2\pi z}}2\ee^{\ii(z-\pi/4)}
                    \bigl(J_0(z)-\ii Y_0(z)\bigr),\label{eq:Adef}\\
 B(z)&=\frac{\sqrt{2\pi z}}2\ee^{-\ii(z-\pi/4)}
                    \bigl(J_0(z)+\ii Y_0(z)\bigr).\label{eq:Bdef}
\end{align}
These functions are holomorphic on $\Q$. With
\begin{equation}\label{eq:Cdef}
 C(z)=A(z)+\ee^{2\ii(z-\pi/4)}B(z),
\end{equation}
we have the exact identity
\begin{equation}\label{eq:factor}
 J_0(z)=\frac{\ee^{-\ii(z-\pi/4)}}{\sqrt{2\pi z}}C(z).
\end{equation}

\begin{lemma}[Horizontal normalization]\label{lem:normalization}
For each fixed $w\in\Q$, as $x\to+\infty$ through real values,
\[
 A(w+x)\longrightarrow1,\qquad B(w+x)\longrightarrow1.
\]
\end{lemma}

The proof from the concrete series and their Neumann integrals is given in
Appendix~\ref{app:normalization}. In particular, this lemma is not inferred
from the differential equation alone.

\begin{proposition}\label{prop:hankel}
For $z\in\Q$ and $r=|z|\ge3$,
\begin{equation}\label{eq:hankel-bound}
 |A(z)-1|,\ |B(z)-1|
 \le\frac{\pi}{8r-\pi}<\frac{23}{50r}.
\end{equation}
\end{proposition}

\begin{proof}
Termwise differentiation of \eqref{eq:Jseries} and \eqref{eq:Yseries}
gives the order-zero Bessel equation for $J_0$ and $Y_0$. Substitution in
\eqref{eq:Adef}--\eqref{eq:Bdef} gives
\begin{equation}\label{eq:normalized-ode}
 F''(z)-2cF'(z)+\frac{F(z)}{4z^2}=0,
 \quad (F,c)=(A,\ii)\ \text{or}\ (B,-\ii).
\end{equation}
Fix either pair and set
\[
 K_c(z,t)=\frac{\ee^{-2ct}-1}{8c(z+t)^2},\qquad t\ge0.
\]
Since $c=\pm\ii$,
\begin{equation}\label{eq:kernel-bound}
 |K_c(z,t)|\le\frac1{4|z+t|^2}
             \le\frac1{4(|z|^2+t^2)}.
\end{equation}
The second inequality uses $\Re z>0$.

We first justify the boundary condition for $F'$. Differentiating
\[
 G_z(t)=F(z+t)+\frac{\ee^{-2ct}-1}{2c}F'(z+t)
\]
and using \eqref{eq:normalized-ode}, we obtain
\begin{equation}\label{eq:boundary-derivative}
 G_z'(t)=-K_c(z,t)F(z+t).
\end{equation}
Take $a=\pi/2$, so that $\ee^{-2ca}=-1$. Integration on $[0,a]$ yields
\[
 \frac{F'(z+a)}c=F(z+a)-F(z)+\int_0^a K_c(z,t)F(z+t)\dd t.
\]
For fixed $w\in\Q$, Lemma~\ref{lem:normalization} and continuity give
$M<\infty$ with $|F(w+t)|\le M$ for all $t\ge0$. Applying the last identity
at $z=w+x$ and using \eqref{eq:kernel-bound} gives
\[
 |F'(w+x+a)|\le |F(w+x+a)-F(w+x)|+
                         \frac{Ma}{4|w+x|^2}\longrightarrow0.
\]
Thus $F'(w+x)\to0$. Since $w$ was arbitrary, $F'(z+t)\to0$ for every
fixed $z\in\Q$. The multiplier of $F'$ in $G_z(t)$ has modulus at most
$1$, so Lemma~\ref{lem:normalization} gives $G_z(t)\to1$. Its derivative
in \eqref{eq:boundary-derivative} is absolutely integrable. Since
$G_z(0)=F(z)$, integration from $0$ to infinity gives
\begin{equation}\label{eq:volterra}
 F(z)=1+\int_0^\infty K_c(z,t)F(z+t)\dd t.
\end{equation}

For fixed $z$ let $M_z=\sup_{s\ge0}|F(z+s)|<\infty$ and
$\delta=\pi/(8|z|)$. Since
\[
 \int_0^\infty|K_c(z,t)|\dd t\le
 \frac14\int_0^\infty\frac{\dd t}{|z|^2+t^2}
 =\frac\pi{8|z|},
\]
equation \eqref{eq:volterra} at every $z+s$, together with $|z+s|\ge|z|$,
implies $|F(z+s)-1|\le\delta M_z$. Taking suprema gives
$M_z\le1+\delta M_z$. For $|z|\ge3$ we have $\delta<1$, so
\[
 |F(z)-1|\le\frac{\delta}{1-\delta}=\frac\pi{8|z|-\pi}.
\]
Finally, $\pi<22/7$ gives
\[
 \frac\pi{8r-\pi}
 \le\frac1r\frac{\pi/8}{1-\pi/24}
 <\frac{33}{73r}<\frac{23}{50r},\qquad r\ge3.
\]
\end{proof}

\section{Preliminary exclusions}\label{sec:prelim}

\begin{lemma}\label{lem:exclusions}
If $z\ne0$ and $J_0(z)=1$, then $|z|>3$ and $z$ lies on neither coordinate axis.
\end{lemma}

\begin{proof}
For $z\ne0$,
\[
 \frac{4(1-J_0(z))}{z^2}
 =\sum_{m=0}^{\infty}\frac{(-z^2/4)^m}{((m+1)!)^2}.
\]
If $|z|\le3$, the first nonconstant term has modulus at most $9/16$,
and successive terms in the nonconstant tail have modulus ratio at most
$1/4$. Thus the tail has modulus at most
$ (9/16)/(1-1/4)=3/4$, and the displayed sum cannot vanish.

For real $y\ne0$ the defining series gives
\[
 J_0(\ii y)=\sum_{m=0}^{\infty}\frac{(y^2/4)^m}{(m!)^2}>1.
\]
For real $x$, the elementary Bessel integral is
\[
 J_0(x)=\frac1\pi\int_0^\pi\cos(x\sin t)\dd t.
\]
It follows, for example, by integrating the uniformly convergent cosine
series. If $x\ne0$, the integrand is at most $1$ everywhere and is strictly
less than $1$ on a nonempty open subinterval near $0$. Therefore $J_0(x)<1$.
\end{proof}

The series also gives $J_0(-z)=J_0(z)$ and
$J_0(\overline z)=\overline{J_0(z)}$. By these symmetries and
Lemma~\ref{lem:exclusions}, it suffices to prove Theorem~\ref{thm:main}
for rays in $\Q$.

\section{The root equation and its geometry}\label{sec:geometry}

\begin{lemma}\label{lem:root-equation}
Suppose $z=x+\ii y=r\ee^{\ii\theta}\in\Q$ and $J_0(z)=1$. Then
\begin{equation}\label{eq:root-decay}
 \ee^{-2y}<\frac1{4r},\qquad |C(z)-1|<\frac3{4r}.
\end{equation}
The principal value $u(z)=\Log C(z)$ satisfies $|u(z)|<1/r$, and for
some $n\in\Z$,
\begin{equation}\label{eq:root-equation}
 z=a_n+\frac{\ii}{2}\Log(2\pi z)-\ii u(z),
 \qquad a_n=2\pi n+\frac\pi4.
\end{equation}
Consequently,
\begin{equation}\label{eq:root-components}
 y=\frac12\log(2\pi r)-\Re u(z),\qquad
 x=a_n-\frac\theta2+\Im u(z).
\end{equation}
\end{lemma}

\begin{proof}
We have $r>3$ by Lemma~\ref{lem:exclusions}. Write
$\varepsilon=23/(50r)$ and $v=\ee^y>1$. The factorization
\eqref{eq:factor} and Proposition~\ref{prop:hankel} imply
\[
 \sqrt{2\pi r}\le(1+\varepsilon)(v+v^{-1}).
\]
For $r\ge3$,
\[
 2\left(1+\frac{23}{50r}\right)\left(1+\frac1{4r}\right)
 \le\frac{2249}{900}<\sqrt{2\pi}.
\]
The final inequality follows on squaring and using $\pi>157/50$.
Since $v\mapsto v+v^{-1}$ is increasing for $v>1$, comparison with
$v=2\sqrt r$ shows that $v>2\sqrt r$. This proves the first part of
\eqref{eq:root-decay}; the second follows from
\[
 |C(z)-1|<\frac1r\left(\frac{23}{50}+\frac14+
                                       \frac{23}{200r}\right)
 \le\frac{449}{600r}<\frac3{4r}.
\]
In particular $C(z)$ lies in the disk of center $1$ and radius $1/4$.
For $|q|<1$ the principal logarithm satisfies
$|\Log(1+q)|\le |q|/(1-|q|)$. Therefore
\[
 |u(z)|<\frac3{4r-3}<\frac1r.
\]
Using \eqref{eq:factor} at the one-point gives
\[
 \exp\left(-\ii(z-\pi/4)-\frac12\Log(2\pi z)+u(z)\right)=1.
\]
The exponent is an integer multiple of $2\pi\ii$. Renaming that integer
gives \eqref{eq:root-equation}. Since $0<\theta<\pi/2$,
$\Log(2\pi z)=\log(2\pi r)+\ii\theta$, proving
\eqref{eq:root-components} without any further branch choice.
\end{proof}

\begin{lemma}\label{lem:geometry}
Every one-point $z=r\ee^{\ii\theta}\in\Q$ satisfies
\begin{equation}\label{eq:geometry}
 r>\frac{13}{2},\qquad \Im z>\frac32,\qquad
 \cos\theta>\frac{15}{16}.
\end{equation}
\end{lemma}

\begin{proof}
We shall use
\begin{equation}\label{eq:log-constants}
 \log(6\pi)<3,\qquad \log(13\pi)>\frac{10}{3}.
\end{equation}
These follow from elementary rational estimates: $8/3<\ee<3$ and
$3<\pi<22/7$ give
\[
 (8/3)^3>132/7>6\pi,\qquad
 \ee^{10}<3^{10}<39^3<(13\pi)^3.
\]
Here $3^{10}=59049<59319=39^3$.
For $r\ge3$, the inequality $\log s\le s-1$ gives
\begin{equation}\label{eq:linear-log}
 L:=\log(2\pi r)=\log(6\pi)+\log(r/3)<2+\frac r3.
\end{equation}
By \eqref{eq:root-components},
\[
 \sin\theta<\frac1r+\frac16+\frac1{r^2}<\frac{11}{18}.
\]
It follows that $\theta<\pi/4$ and $\cos\theta>2/3$. Thus
\[
 a_n=x+\frac\theta2-\Im u(z)>
        \frac{2r}{3}-\frac1r>\frac53>\frac\pi4,
\]
so $n\ge1$. Using the real equation once more,
\[
 r>x>a_n-\frac\theta2-\frac1r>
                      \frac{17\pi}{8}-\frac1r.
\]
First $r>3$ and $\pi>3$ give $r>6$. Substituting this improvement and
$\pi>157/50$ yields
\[
 r>\frac{17\pi}{8}-\frac16>
                         \frac{7807}{1200}>\frac{13}{2}.
\]
Now \eqref{eq:log-constants} and the imaginary equation give
\[
 y>\frac12\log(13\pi)-\frac2{13}>
                         \frac53-\frac2{13}=\frac{59}{39}>\frac32.
\]
Finally, \eqref{eq:linear-log} implies
\[
 \sin\theta<\frac2{13}+\frac16+\frac4{169}
                 =\frac{349}{1014}.
\]
Since $(349/1014)^2+(15/16)^2<1$ and $\cos\theta>0$, the last
inequality in \eqref{eq:geometry} follows.
\end{proof}

\section{Equal phase indices and short separation}\label{sec:close}

\begin{lemma}\label{lem:close}
Suppose $z_j=r_j\ee^{\ii\theta}\in\Q$, $J_0(z_j)=1$, and $r_1<r_2$.
Let $n_j$ be the integers in \eqref{eq:root-equation}. Then
\[
 n_1=n_2,\qquad |z_2-z_1|<\frac{64}{195}<\frac13.
\]
\end{lemma}

\begin{proof}
Set $\Delta=r_2-r_1>0$ and $u_j=u(z_j)$. Subtracting the two root
equations, and using the common principal argument, gives
\begin{equation}\label{eq:difference}
 \Delta\ee^{\ii\theta}=2\pi(n_2-n_1)
       +\frac{\ii}{2}\log\frac{r_2}{r_1}-\ii(u_2-u_1).
\end{equation}
We have $|u_2-u_1|<2/r_1$ and
$\log(r_2/r_1)\le\Delta/r_1$. The imaginary part of
\eqref{eq:difference} therefore implies
\[
 \Delta\sin\theta<\frac\Delta{2r_1}+\frac2{r_1},
 \qquad (\Im z_1-\half)\Delta<2.
\]
Since $\Im z_1>3/2$, we obtain $\Delta<2$. Taking real parts in
\eqref{eq:difference} now gives
\[
 |2\pi(n_2-n_1)|\le\Delta\cos\theta+|\Im(u_2-u_1)|
                  <2+\frac2{r_1}<2+\frac4{13}<2\pi.
\]
It follows that $n_1=n_2$. Taking real parts again,
\begin{equation}\label{eq:same-phase-real}
 \Delta\cos\theta=\Im(u_2-u_1)<\frac2{r_1}<\frac4{13}.
\end{equation}
Since $\cos\theta>15/16$, this yields $\Delta<64/195<1/3$.
\end{proof}

\section{The local logarithm and uniqueness}\label{sec:local}

\begin{lemma}\label{lem:local}
Let $z\in\Q$ be a one-point and put $r=|z|$. On the closed unit disk
$\overline D(z,1)$ the function $C$ satisfies $|C(w)-1|<5/12$.
Consequently $u=\Log C$ is holomorphic on a neighborhood of that disk,
$|u(w)|<3/5$ there, and
\begin{equation}\label{eq:cauchy}
 |u'(w)|\le\frac9{10}\qquad (|w-z|<1/3).
\end{equation}
\end{lemma}

\begin{proof}
By Lemma~\ref{lem:geometry}, $\Im z>3/2$ and
$\Re z=r\cos\theta>(13/2)(15/16)>1$. Thus
$\overline D(z,1)\subset\Q$. For $|w-z|\le1$, we have
$|w|\ge r-1>3$. Proposition~\ref{prop:hankel} gives
\[
 |A(w)-1|,\ |B(w)-1|<\frac{23}{50(r-1)}<\frac{11}{20r}.
\]
Also, by \eqref{eq:root-decay},
\[
 |\ee^{2\ii(w-\pi/4)}|\le\ee^2\ee^{-2\Im z}
                      <\frac{\ee^2}{4r}<\frac{19}{10r}.
\]
Here $\ee<11/4$ suffices for the last inequality. Hence
\begin{align*}
 |C(w)-1|
 &<\frac1r\left\{\frac{11}{20}+\frac{19}{10}
                                  \left(1+\frac{11}{20r}\right)\right\}\\
 &<\frac{1697}{4225}<\frac5{12}.
\end{align*}
The principal logarithm is therefore holomorphic on a neighborhood of
the closed disk. For $|q|<1$, its Taylor series gives
\[
 |\Log(1+q)|\le |q|+\frac{|q|^2}{2(1-|q|)}.
\]
Consequently
\[
 |u(w)|<\frac5{12}+
       \frac{(5/12)^2}{2(1-5/12)}=\frac{95}{168}<\frac35.
\]
If $|w-z|<1/3$, the closed disk of center $w$ and radius $2/3$ lies
inside $D(z,1)$. Cauchy's estimate gives
$|u'(w)|\le (3/5)/(2/3)=9/10$.
\end{proof}

\begin{proof}[Proof of Theorem~\ref{thm:main}]
By the symmetries and Lemma~\ref{lem:exclusions}, a counterexample would
give two one-points $z_j=r_j\ee^{\ii\theta}\in\Q$ with $r_1<r_2$.
Lemma~\ref{lem:close} gives equal phase indices and $\Delta=r_2-r_1<1/3$.
The logarithm in Lemma~\ref{lem:local}, centered at $z_1$, agrees at both
one-points with the principal values in Lemma~\ref{lem:root-equation}.
The segment joining the points lies in $D(z_1,1/3)$, so
\[
 |u(z_2)-u(z_1)|\le\frac9{10}|z_2-z_1|=\frac9{10}\Delta.
\]
But \eqref{eq:same-phase-real} gives
\[
 \Delta\cos\theta=\Im\bigl(u(z_2)-u(z_1)\bigr)
                         \le\frac9{10}\Delta,
\]
contrary to $\cos\theta>15/16>9/10$. This proves the theorem.
\end{proof}

\section{Formal verification and reproducibility}\label{sec:formal}

Theorem~\ref{thm:main} is formalized in Lean~4~\cite{Lean4} with
mathlib~\cite{Mathlib}. The development defines $J_0$ by the actual
power series \eqref{eq:Jseries}, proves its summability at every complex
argument, and retains the following exact target: for every real angle and
every two positive radii, equality of both Bessel values to $1$ implies
equality of the radii.

In the namespace \code{BesselRayUniqueness}, the final declaration is
\begin{verbatim}
theorem hayman245 : Hayman245
\end{verbatim}
The predicate is unfolded in \code{besselJ0_ray_unique}, in
\code{HankelValueLimits.lean}. Neither theorem has a hypothesis asserting
a special-function estimate or a limiting normalization. Earlier
conditional reduction theorems remain in the development, but their
premises are explicitly supplied in the final proof.

The principal correspondence between the mathematical argument and the
source is recorded in Table~\ref{tab:formal}. The appendix below follows
the analytical route used in the formalization, rather than replacing it
by a citation to an asymptotic expansion.

\begin{table}[ht]
\caption{Principal parts of the proof and their Lean modules.}
\label{tab:formal}
\small
\begin{tabularx}{\textwidth}{@{}>{\raggedright\arraybackslash}p{.38\textwidth}
  >{\raggedright\arraybackslash}X@{}}
\toprule
Mathematical step & Modules in \code{BesselRayUniqueness/}\\
\midrule
Concrete series and axis exclusions &
\code{Basic}, \code{SmallDisk}, \code{RealIntegral}, \code{ImaginaryAxis}\\
Uniform bound, Proposition~\ref{prop:hankel} &
\code{BesselODE}, \code{HankelODE}, \code{HankelKernel},
\code{HankelBoundary}, \code{HankelAsymptotic}\\
Root logarithm and geometry &
\code{CoefficientBounds}, \code{PhaseEquation}, \code{RootBounds}\\
Separation and local uniqueness &
\code{RootGeometry}, \code{LogCorrection}, \code{LocalUniqueness}\\
Concrete normalization, Appendix~\ref{app:normalization} &
\code{NeumannIntegral}, \code{LaplaceGamma}, \code{EndpointRemainder},
\code{TailRemainder}, \code{NeumannAsymptotic}, \code{HankelValueLimits}\\
Final theorem and dependency checks &
\code{HankelValueLimits}, \code{Audit}\\
\bottomrule
\end{tabularx}
\end{table}

The checked toolchain is \code{leanprover/lean4:v4.34.0-rc2}; the mathlib
revision is
\begin{center}\small\code{85e3a25e006c35636f0e53b0e9296caca2685bc0}.\end{center}
The complete project builds with \code{lake build}. The command
\begin{verbatim}
lake env lean BesselRayUniqueness/Audit.lean
\end{verbatim}
checks the recorded theorem types and $90$ guarded axiom reports. The
final theorem depends only on the standard logical axioms
\code{propext}, \code{Classical.choice}, and \code{Quot.sound}.
There is no \code{sorryAx} or additional analytic axiom in its dependency
closure. Numerical root finding, winding-number calculations, and
computer-certified lists of zeros are not proof inputs.

The source repository for the companion Lean~4 formalization is
\begin{center}
\url{https://github.com/Theophilus1030/bessel-ray-uniqueness}.
\end{center}

\begin{remark}[Scope of the certificate]
Kernel verification certifies the formal statement and its proof, not
the historical novelty of the statement, the adequacy of bibliographic
coverage, or every sentence of the informal exposition. The correspondence
between the stated problem and the formal definitions is made explicit
above. Corollary~\ref{cor:two-radius} additionally uses the classical
Delsarte--Lions theorem and a standard smoothing argument; these inputs
and the harmonic-function corollary are not included in the Lean
development. The machine-checked result is Theorem~\ref{thm:main}.
This manuscript is an author-review draft.
\end{remark}

\appendix
\section{Normalization from the Neumann integrals}\label{app:normalization}

We give a proof of Lemma~\ref{lem:normalization} with the endpoint errors
needed for the logarithmic integral. All asymptotic statements in this
appendix hold as a real variable $x\to+\infty$, with the other parameters
fixed. Uniformity in the horizontal shift is not required.

\subsection{Exact integral representations}

For $z\in\Q$, the concrete series satisfy
\begin{align}
 J_0(z)&=\frac2\pi\int_0^{\pi/2}\cos(z\cos t)\dd t,
                                                    \label{eq:Jneumann}\\
 Y_0(z)&=\frac4{\pi^2}\int_0^{\pi/2}\cos(z\cos t)
           \bigl(\gamma+\Log(2z)+2\log\sin t\bigr)\dd t.
                                                    \label{eq:Yneumann}
\end{align}
These are classical integral formulas; compare the Bessel and Neumann
integrals in~\cite[\S10.9(i)]{DLMFintegrals}. For completeness their
connection with \eqref{eq:Jseries}--\eqref{eq:Yseries} can be seen directly.
The beta integral and its logarithmic derivative give
\begin{align*}
 I_m&:=\int_0^{\pi/2}\cos^{2m}t\dd t
       =\frac{\pi(2m)!}{2\cdot4^m(m!)^2},\\
 \int_0^{\pi/2}\cos^{2m}t\log\sin t\dd t
      &=I_m\left(-\log2-\frac{H_m}{2}\right).
\end{align*}
The second identity follows by differentiating
$\int_0^{\pi/2}\sin^{s-1}t\cos^{2m}t\dd t
=\half B(s/2,m+1/2)$ at $s=1$. Differentiation is justified by
the integrability of $\sin^{s-1}t\,|\log\sin t|$ for $s$ in a
neighborhood of $1$.

Expanding the cosine and integrating yields \eqref{eq:Jneumann} and
\[
 \int_0^{\pi/2}\cos(z\cos t)\log\sin t\dd t
 =-\frac\pi2\log2\,J_0(z)
  -\frac\pi4\sum_{m=0}^{\infty}H_m\frac{(-z^2/4)^m}{(m!)^2}.
\]
The interchanges are justified by uniform convergence of the cosine
series and an integrable multiple of $|\log\sin t|$.
Using $\Log(2z)-2\log2=\Log(z/2)$ gives \eqref{eq:Yneumann}.
In the Lean development, the logarithmic moment identity is instead
obtained by integration by parts and induction; both derivations give
the same exact moments.

The substitution $u=1-\cos t$ transforms these identities into
\begin{align}
 J_0(z)&=\frac2\pi\int_0^1
       \frac{\cos(z(1-u))}{\sqrt{u(2-u)}}\dd u,
                                               \label{eq:Jendpoint}\\
 Y_0(z)&=\frac4{\pi^2}\int_0^1
       \frac{\cos(z(1-u))}{\sqrt{u(2-u)}}
       \bigl(\gamma+\Log(2z)+\log u+\log(2-u)\bigr)\dd u.
                                               \label{eq:Yendpoint}
\end{align}
The integrable endpoint singularities cause no boundary terms.

\subsection{A quantitative endpoint comparison}

For $k\in\C$, set
\begin{align}
 P_k(x)&=\int_0^1\frac{\ee^{ku}\ee^{-\ii xu}}{\sqrt{u(2-u)}}\dd u,
                                                     \label{eq:Pdef}\\
 Q_k(x)&=\int_0^1\frac{\ee^{ku}\ee^{-\ii xu}}{\sqrt{u(2-u)}}
             \bigl(\log u+\log(2-u)-\log2\bigr)\dd u.
                                                     \label{eq:Qdef}
\end{align}
The damped model integrals are
\[
 L(c)=\int_0^\infty u^{-1/2}\ee^{-cu}\dd u,
 \qquad M(c)=\int_0^\infty u^{-1/2}\log u\,\ee^{-cu}\dd u
 \quad(\Re c>0).
\]

\begin{lemma}\label{lem:comparison}
For each fixed $k\in\C$,
\begin{equation}\label{eq:comparison}
 P_k(x)=\frac1{\sqrt2}L(1+\ii x)+O_k(x^{-1}),\qquad
 Q_k(x)=\frac1{\sqrt2}M(1+\ii x)+O_k(x^{-1}).
\end{equation}
\end{lemma}

\begin{proof}
If $F$ is absolutely continuous on $[0,1]$ with $F'\in L^1(0,1)$,
integration by parts gives, for $x>0$,
\begin{equation}\label{eq:ibp}
 \left|\int_0^1 F(u)\ee^{-\ii xu}\dd u\right|
 \le\frac{|F(1)|+|F(0)|+\int_0^1|F'(u)|\dd u}{x}.
\end{equation}
In particular this applies to $F(u)=\sqrt u\,h(u)$ and to
$F(u)=\sqrt u\log u\,h(u)$, where $h$ is holomorphic on a
neighborhood of $[0,1]$ and the second function is assigned value $0$
at $u=0$. Their derivatives are bounded by integrable combinations of
$u^{-1/2}$ and $u^{-1/2}|\log u|$ near $0$.

Put $f_k(u)=\ee^{ku}(2-u)^{-1/2}$. The analytic functions
\[
 f_k(u)-2^{-1/2}\ee^{-u},\qquad
 f_k(u)\bigl(\log(2-u)-\log2\bigr)
\]
vanish at $u=0$ and are therefore $u$ times analytic functions near
$[0,1]$. It follows that the finite-interval difference for $P_k$ has
the form in \eqref{eq:ibp} with weight $\sqrt u\,h(u)$.
The difference for $Q_k$ is a sum of weights of the forms
$\sqrt u\log u\,h(u)$ and $\sqrt u\,h(u)$. Both finite-interval
errors are consequently $O_k(x^{-1})$.

To replace the finite models by $L$ and $M$, apply integration by parts
on $[1,R]$ to $u^{-1/2}\ee^{-u}$ and
$u^{-1/2}\log u\,\ee^{-u}$ and let $R\to\infty$. Each weight
and its derivative are integrable on $[1,\infty)$, and each weight
tends to zero. Their oscillatory tails are thus $O(x^{-1})$, proving
\eqref{eq:comparison}.
\end{proof}

The strength of \eqref{eq:comparison} is important: its errors remain
negligible after multiplication by $\sqrt x\log x$. A bare
$o(x^{-1/2})$ estimate for $P_k$ would not by itself suffice below.

\subsection{The half-power model and logarithmic cancellation}

The gamma integral and its derivative in the exponent give
\begin{align}
 L(c)&=\sqrt\pi\,c^{-1/2},\label{eq:Lmodel}\\
 M(c)&=\sqrt\pi\,c^{-1/2}
                   \bigl(-\gamma-2\log2-\Log c\bigr).
                                                \label{eq:Mmodel}
\end{align}
For example, first evaluate
$\int_0^\infty u^{s-1}\ee^{-cu}\dd u=c^{-s}\Gamma(s)$ for
positive real $c$, extend to $\Re c>0$ by holomorphy, and differentiate
at $s=1/2$. The local integrable majorants at zero and exponential
decay at infinity justify these operations. The values used are
$\Gamma(1/2)=\sqrt\pi$ and
$\Gamma'(1/2)=\sqrt\pi(-\gamma-2\log2)$; see~\cite{DLMFgamma}.

Let
\[
 d(x)=\log x+\gamma+2\log2,\qquad
 c_-=\sqrt{\frac\pi2}\ee^{-\ii\pi/4},\qquad
 c_+=\sqrt{\frac\pi2}\ee^{\ii\pi/4}.
\]
Since
$\sqrt x(1+\ii x)^{-1/2}\to\ee^{-\ii\pi/4}$ and
$\Log(1+\ii x)-\log x\to\ii\pi/2$,
Lemma~\ref{lem:comparison} implies
\begin{align}
 \sqrt x\,P_k(x)&\longrightarrow c_-,\label{eq:Pminus-limit}\\
 \sqrt x\bigl(Q_k(x)+d(x)P_k(x)\bigr)
        &\longrightarrow-\frac{\ii\pi}{2}c_-.
                                                    \label{eq:Qminus-limit}
\end{align}
Indeed the two error contributions are $O(x^{-1/2})$ and
$O(x^{-1/2}\log x)$, respectively, and both tend to zero.
Conjugating the integrals with parameter $\overline{k}$ gives
\begin{align}
 \sqrt x\,P_k(-x)&\longrightarrow c_+,\label{eq:Pplus-limit}\\
 \sqrt x\bigl(Q_k(-x)+d(x)P_k(-x)\bigr)
        &\longrightarrow\frac{\ii\pi}{2}c_+.
                                                    \label{eq:Qplus-limit}
\end{align}
These limits hold for arbitrary fixed complex $k$, not only real $k$.

\subsection{Recombination into the concrete normalized functions}

Fix $w\in\Q$ and write $z=w+x$. Define
\[
 E(z)=\Log z+\gamma+2\log2,
\]
and abbreviate
\begin{align*}
 P_-(x)&=P_{-\ii w}(x),&P_+(x)&=P_{\ii w}(-x),\\
 T_-(x)&=Q_{-\ii w}(x)+E(z)P_-(x),&
 T_+(x)&=Q_{\ii w}(-x)+E(z)P_+(x).
\end{align*}
The principal logarithm satisfies $\Log(w+x)-\log x\to0$.
Thus \eqref{eq:Pminus-limit}--\eqref{eq:Qplus-limit} give
\begin{equation}\label{eq:PT-limits}
 \sqrt x\,P_\pm(x)\to c_\pm,\qquad
 \sqrt x\,T_\pm(x)\to\pm\frac{\ii\pi}{2}c_\pm.
\end{equation}
Euler's formula in \eqref{eq:Jendpoint}--\eqref{eq:Yendpoint}, with
$\Log(2z)=\Log z+\log2$, yields the exact identities
\begin{align}
 J_0(z)&=\frac1\pi\bigl(\ee^{\ii z}P_-(x)
                              +\ee^{-\ii z}P_+(x)\bigr),\label{eq:Jwaves}\\
 Y_0(z)&=\frac2{\pi^2}\bigl(\ee^{\ii z}T_-(x)
                              +\ee^{-\ii z}T_+(x)\bigr).\label{eq:Ywaves}
\end{align}
For $s\in\{1,-1\}$ put
\[
 U_\pm^{(s)}(x)=\sqrt x\left(P_\pm(x)+s\frac{2\ii}\pi T_\pm(x)\right).
\]
Equation \eqref{eq:PT-limits} states precisely that
\begin{equation}\label{eq:U-limits}
 U_-^{(-1)}\to0,\quad U_+^{(-1)}\to2c_+,
 \qquad U_-^{(1)}\to2c_-,\quad U_+^{(1)}\to0.
\end{equation}
Substituting \eqref{eq:Jwaves}--\eqref{eq:Ywaves} into the definitions of
$A$ and $B$ gives
\begin{align}
 A(w+x)&=S(x)\left\{
    \ee^{\ii(2z-\pi/4)}U_-^{(-1)}(x)
           +\ee^{-\ii\pi/4}U_+^{(-1)}(x)\right\},\label{eq:Awaves}\\
 B(w+x)&=S(x)\left\{
    \ee^{\ii\pi/4}U_-^{(1)}(x)
           +\ee^{-\ii(2z-\pi/4)}U_+^{(1)}(x)\right\},\label{eq:Bwaves}
\intertext{where}
 S(x)&=\frac{\sqrt{2\pi(w+x)}}{2\pi\sqrt x}
                      \longrightarrow\frac{\sqrt{2\pi}}{2\pi}.
                                                        \label{eq:Slimit}
\end{align}
For fixed $w$, the two oscillatory factors in
\eqref{eq:Awaves}--\eqref{eq:Bwaves} have constant moduli
$\ee^{-2\Im w}$ and $\ee^{2\Im w}$, respectively.
They therefore preserve the zero limits in \eqref{eq:U-limits}, even
though the factors themselves need not converge. The surviving constants are
\[
 \frac{\sqrt{2\pi}}{2\pi}\ee^{-\ii\pi/4}(2c_+)=1,
 \qquad
 \frac{\sqrt{2\pi}}{2\pi}\ee^{\ii\pi/4}(2c_-)=1.
\]
This proves Lemma~\ref{lem:normalization} and completes the analytic input
to Theorem~\ref{thm:main}.

\end{document}